\documentclass[12pt,letterpaper]{amsart}
\usepackage[T1]{fontenc}
\usepackage{lmodern}
\usepackage[hmargin=1in,vmargin=1.0in,headheight=15pt,headsep=19pt,footskip=30pt]{geometry}
\usepackage{etoolbox}
\usepackage{amsmath,amssymb,amsthm,mathtools}
\usepackage[expansion=false]{microtype}
\usepackage[bookmarksnumbered=true,colorlinks=true,linkcolor=black,citecolor=black,urlcolor=black]{hyperref}
\hypersetup{pdftitle={Volume Comparison and Spectral Pinching for K\"ahler Manifolds with Positive Ricci Curvature},pdfauthor={Yifan Xiao and Linfeng Zhou},pdfkeywords={Kahler manifolds, Ricci curvature, volume comparison, Green function, rigidity, spectral pinching}}
\makeatletter
\renewcommand{\@seccntformat}[1]{\textup{\S\csname the#1\endcsname}\enspace}
\renewcommand{\@settitle}{%
  \begin{center}
    \bfseries\fontsize{12.5}{16.5}\selectfont
    \uppercasenonmath\@title\@title
  \end{center}}
\renewcommand{\@setauthors}{%
  \begingroup
    \centering\normalfont\scshape
    \author@andify\authors
    \vspace{.5\baselineskip}\authors\par
    \vspace{.85\baselineskip}
  \endgroup}
\patchcmd{\abstract}{\Small}{\small}{}{}
\patchcmd{\abstract}{\leftmargin3pc}{\leftmargin2pc}{}{}
\patchcmd{\@setaddresses}{\footnotesize}{\small\raggedright}{}{}
\newcommand{\displayspacing}{%
  \abovedisplayskip=8pt plus 2pt minus 2pt
  \belowdisplayskip=8pt plus 2pt minus 2pt
  \abovedisplayshortskip=3pt plus 2pt
  \belowdisplayshortskip=5pt plus 2pt minus 1pt
  \jot=4.5pt}
\makeatother
\numberwithin{equation}{section}
\newtheorem{theorem}{Theorem}[section]
\newtheorem{proposition}[theorem]{Proposition}
\newtheorem{lemma}[theorem]{Lemma}
\newtheorem{corollary}[theorem]{Corollary}
\theoremstyle{remark}
\newtheorem{remark}[theorem]{Remark}
\newcommand{\CP}{\mathbb{CP}}
\newcommand{\R}{\mathbb{R}}
\newcommand{\Ric}{\operatorname{Ric}}
\newcommand{\tr}{\operatorname{tr}}
\newcommand{\divg}{\operatorname{div}}
\newcommand{\Id}{\operatorname{Id}}
\newcommand{\FS}{\mathrm{FS}}
\newcommand{\dd}{\,d}
\newcommand{\ip}[2]{\langle #1,#2\rangle}
\newcommand{\defect}{\mathcal R}
\newcommand{\Vstar}{V_*}
\newcommand{\Rstar}{R_*}
\newcommand{\Oinf}{O_\infty}
\newcommand{\abs}[1]{\lvert #1\rvert}
\newcommand{\norm}[1]{\lVert #1\rVert}
\allowdisplaybreaks[2]

\title[Volume comparison and spectral pinching]{Volume Comparison and Spectral Pinching\\
  for K\"ahler Manifolds with Positive Ricci Curvature}
\author{Yifan Xiao}
\address{The Fundamental Science Research Center for Geometry and Algebra, School of Mathematical Sciences, East China Normal University, Shanghai 200241, China}
\email{51275500015@stu.ecnu.edu.cn}
\author{Linfeng Zhou}
\address{School of Mathematical Sciences, Shanghai Key Laboratory of PMMP, East China Normal University, Shanghai 200241, China}
\email{lfzhou@math.ecnu.edu.cn}
\begin{document}

\begin{abstract}
Let $M$ be a complete K\"ahler manifold of complex dimension $m\geq2$
with $\Ric\geq(m+1)g$. We use the Green function of
$m-1-\tfrac12\Delta$ to compare the volumes of certain domains
in $M$ with those of geodesic balls in $\CP^m$. As a consequence,
we obtain another proof of Zhang's volume comparison and rigidity
theorem. We also give an integral formula for the volume deficit.
If the relative volume deficit $\varepsilon$ is sufficiently small,
the first $m^2+2m$ positive eigenvalues of $-\Delta$ lie between
$2(m+1)$ and $2(m+1)+C_m\varepsilon$, where $C_m$ depends only
on $m$. The order of this estimate is sharp.
\end{abstract}
\maketitle
\displayspacing
\setcounter{section}{-1}

\section{Introduction}\label{sec:intro}

On $\CP^m$, $m\geq2$, we take the Fubini--Study metric of
constant holomorphic sectional curvature $2$. Then
$\Ric=(m+1)g_{\FS}$ and the volume of a geodesic ball of radius $r$ is
\[
 V(r)=V_*v_0(r)^m,\qquad v_0(r)=\sin^2\frac r{\sqrt2},\qquad
 V_*=\frac{(2\pi)^m}{m!},\qquad 0\leq r\leq R_*=\frac{\pi}{\sqrt2}.
\]
Here $V_*$ and $R_*$ denote the volume and diameter of $\CP^m$.
As a function of the distance $r$ from $p$, $v_0$ is smooth across
the cut locus of $p$.

Let $b_0=\sqrt{2v_0}$. The ball of radius $b_0$ in $\R^{2m}$ has
volume $V(r)$, and its radius is asymptotic to $r$ at $p$. The
Euclidean Green function at $b_0$ is a constant multiple of
$b_0^{2-2m}$, and hence of $v_0^{1-m}$. On $\CP^m$,
\[
 |\nabla v_0|^2=2v_0(1-v_0),\qquad
 \Delta v_0=2m-2(m+1)v_0,
\]
where $\Delta=\divg\nabla$ is the real Laplacian. Consequently
\[
 \tfrac12\Delta(v_0^{1-m})=(m-1)v_0^{1-m}\qquad\text{off }p.
\]
We are thus led to the shifted Laplacian
\[
                    L=m-1-\tfrac12\Delta .
\]
The kernel $v_0^{1-m}$ also occurs in Helgason's work on the
Radon transform \cite[Lemma~6.2]{Helgason} (see Remark~\ref{rem:helgason}).

When the Ricci curvature is nonnegative, Colding \cite{Colding}
and subsequently Colding and Minicozzi \cite{CM} obtained
monotonicity formulas involving powers of the Green function.

For positive Ricci curvature, Manea \cite[Theorem~1.1 and Section~6]{Manea}
used the following observation. On the round sphere of dimension
$d\geq3$ and curvature $k>0$, the conformal Laplacian and its
Green function are, up to constant factors,
\[
 -\Delta+\frac{d(d-2)}4\,k,\qquad
 \left(\frac{2}{\sqrt{k}}\sin\frac{\sqrt{k}\,r}{2}\right)^{2-d}.
\]
On a closed manifold with $\Ric\geq(d-1)kg$, Manea used the same
operator and inverted the second formula to define a substitute
for the distance. The resulting gradient estimate and monotonicity
formulas imply Bishop's volume bound in dimension four.

In the case of $\CP^m$ the geodesic spheres are not umbilical.
Their principal curvatures in the Hopf direction $J\nabla r$
and in the remaining directions are, respectively,
\[
 \sqrt2\cot(\sqrt2r),\qquad \frac1{\sqrt2}\cot\frac r{\sqrt2}.
\]
Thus the inequality $|\nabla^2r|^2\geq(\Delta r)^2/(2m-1)$ in
Bishop's proof is strict on $\CP^m$. Li and Wang \cite{LiWang}
compared the two parts of the Hessian separately under a lower
bound on the holomorphic bisectional curvature. Ni and Zheng
\cite{NiZheng} used lower bounds on the holomorphic sectional
curvature and the orthogonal Ricci curvature. Under a Ricci lower
bound alone, the radial volume density may exceed that of $\CP^m$
even near the center (Proposition~\ref{prop:counter}). For results
on small balls and on the average Laplacian of the distance function
under additional assumptions, see Liu \cite{LiuLocal,LiuRicci}.

We shall use the Green function of $L$ to construct a family of
curves issuing from a point $p$. Let $M$ be a complete K\"ahler
manifold of complex dimension $m$ with $\Ric\geq(m+1)g$. All
manifolds are assumed to be connected. We denote the volume and
area elements by $dV$ and $dA$, and the geodesic ball of radius
$R$ about $p$ by $B_p(R)$. For $p\in M$, let $G_p$ be the positive
Green function of $L$ normalized by
\[
 LG_p=m(m-1)V_*\delta_p .
\]
Put
\[
 v_p=G_p^{-1/(m-1)},\qquad f_p=\log v_p,\qquad
 Y=\nabla f_p,\quad K=JY,\quad x=\tfrac12|Y|^2 .
\]
The gradient field $Y$ is normal to the regular level sets of $f_p$
and the Hamiltonian field $K$ is tangent to them. On $\CP^m$,
their accelerations are related by
\[
             -\nabla_Y Y=2Y-\nabla_KK=(1+x)Y .
\]
On $M$, the K\"ahler condition gives $\nabla K=J\nabla^2 f_p$
and $\Ric(K,K)=\Ric(Y,Y)$. Thus the divergences of $\nabla_Y Y$
and $\nabla_K K$ contain the same Ricci term, while the squared
norm of the Hermitian part of $\nabla^2 f_p$ occurs with opposite
signs. This allows us to preserve the flux on $\CP^m$ and to
cancel the terms linear in the difference between $\nabla^2 f_p$
and the model Hessian.

Let
\[
 P(x)=\int_0^1(1+tx)^{m-1}\dd t,\qquad
 F(x)=\frac{P(x)-1}{m-1}.
\]
On $M\setminus\{p\}$ set
\begin{equation}\label{eq:introfield}
 2X_p=\frac{F(x)}{x(1+x)}(2Y-\nabla_KK)-F'(x)\nabla_Y Y,
 \qquad D_p=-1-\divg X_p .
\end{equation}
Here $F(x)/(x(1+x))$ is understood to be $1/2$ at $x=0$.
On $\CP^m$ the flux of $X_p$ across $\partial B_p(r)$ is
$V_*-V(r)$. Hence the time it takes an integral curve of $X_p$
to reach $\partial B_p(r)$ is
\[
 s(r)=\int_0^r\frac{V'(u)}{V_*-V(u)}\dd u
     =-\log\left(1-\frac{V(r)}{V_*}\right).
\]
For $\theta\in S_pM$, denote by $\Phi_p(r,\theta)$ the point
at time $s(r)$ on the integral curve of $X_p$ issuing from $p$
in the direction $\theta$. We justify this parametrization in
Lemma~\ref{thm:flow}. Set $r_p(\Phi_p(r,\theta))=r$ and $r_p(p)=0$.
For $0<R\leq R_*$, let
\[
 \Omega_p(R)=\{p\}\cup\Phi_p((0,R)\times S_pM),\qquad
 W_p(R)=\operatorname{Vol}(\Omega_p(R)).
\]
On $\CP^m$, $\Phi_p(r,\theta)=\exp_p(r\theta)$ and $\Omega_p(R)=B_p(R)$.
In general the two domains need not coincide (Remark~\ref{rem:ordering}).

\begin{theorem}\label{thm:relative}
Let $M$ be a complete K\"ahler manifold of complex dimension $m$ with
$\Ric\geq(m+1)g$. For every $p\in M$, $\Omega_p(R_*)$ has full measure
in $M$ and $D_p$ is nonnegative and integrable. For $0<R<R_*$,
\begin{align}
 V(R)-W_p(R)
 &=\int_{\Omega_p(R)}\frac{V(R)-V(r_p)}{V_*-V(r_p)}D_p\dd V,
 \label{eq:relgap}\\
 -\frac{d}{dR}\frac{W_p(R)}{V(R)}
 &=\frac{V'(R)}{V(R)^2}\int_{\Omega_p(R)}
          \frac{V(r_p)}{V_*-V(r_p)}D_p\dd V.\label{eq:reldiff}
\end{align}
In particular, $W_p(R)/V(R)$ is nonincreasing and tends to $1$ as
$R\to0$. If its derivative vanishes at $R\in(0,R_*)$, then
$\Omega_p(R)=B_p(R)$ and this ball is biholomorphically isometric to
a ball of radius $R$ in $\CP^m$. The same conclusion holds at $R_2$
if $W_p(R_1)/V(R_1)=W_p(R_2)/V(R_2)$ for $0<R_1<R_2\leq R_*$.
\end{theorem}

For $m\geq2$, we obtain the following result by letting $R\to R_*$ in
Theorem~\ref{thm:relative}.

\begin{corollary}[Zhang {\cite[Theorem~1.1]{Zhang}}]\label{thm:zhang}
Let $M$ be a complete K\"ahler manifold of complex dimension
$m\geq1$ with $\Ric\geq(m+1)g$. Then
\[
                     \operatorname{Vol}(M)\leq\frac{(2\pi)^m}{m!}.
\]
Equality holds if and only if $M$ is biholomorphically isometric to
$\CP^m$ with the Fubini--Study metric.
\end{corollary}

For K\"ahler--Einstein Fano manifolds the volume bound was proved
by Fujita \cite{Fujita}. Zhang \cite{Zhang} proved the general
case by means of the $\delta$-invariant and Newton--Okounkov bodies.
Datar and Seshadri \cite{DS} gave a proof using holomorphic
cotensors. For $m\geq2$, Proposition~\ref{thm:deficit} gives
\[
 V_*-\operatorname{Vol}(M)=\int_M D_p\dd V .
\]

We shall also estimate the eigenvalues of $M$ when its volume
is close to $V_*$. On $\CP^m$ the functions $v_0-m/(m+1)$, as $p$
varies, span the first eigenspace of dimension $m^2+2m$.
On $M$ we use the functions $v_p$ with their means subtracted
as test functions. Denote by
$\lambda_1\leq\lambda_2\leq\cdots$ the positive eigenvalues of
$-\Delta$, counted with multiplicity, and put
$\varepsilon=1-\operatorname{Vol}(M)/V_*$.

\begin{theorem}\label{thm:spectrum}
Let $M$ be a complete K\"ahler manifold of complex dimension $m$ with
$\Ric\geq(m+1)g$. There are constants $\varepsilon_m,C_m>0$ depending
only on $m$ such that, if $\varepsilon\leq\varepsilon_m$, then
\[
 0\leq\lambda_j-2(m+1)\leq C_m\varepsilon,\qquad 1\leq j\leq m^2+2m.
\]
The linear dependence on $\varepsilon$ is optimal.
\end{theorem}

The convergence of these eigenvalues as $\varepsilon\to0$ follows
from the results of Datar, Seshadri and Song \cite{DSS} and of
Cheeger and Colding \cite{CC}. In the other direction, Chu, Wang
and Zhang \cite{CWZ} proved rigidity when $\lambda_{m^2+3}=2(m+1)$.
See also Wang \cite{HW} for an almost rigidity theorem.

Section~\ref{sec:curvature} contains the computations on $\CP^m$.
In Section~\ref{sec:hessian} we study $G_p$ on $M$ and use the
K\"ahler structure to derive two divergence formulas. A suitable
linear combination of these formulas gives $D_p\geq0$ in
Section~\ref{sec:divergence}. We prove Theorem~\ref{thm:relative}
and Corollary~\ref{thm:zhang} in Section~\ref{sec:comparison}.
In Section~\ref{sec:spectrum} we use the sum of the two formulas
to prove Theorem~\ref{thm:spectrum}.

\section{The projective model}\label{sec:curvature}
We use real traces and norms and choose the sign of $R$ so that
$\tr R(\cdot,u)u=\Ric(u,u)$. Let $d\theta$ denote the area element
of the unit sphere in $T_p\CP^m$.

\begin{proposition}\label{prop:model}
On $\CP^m$ the radial curvature operator $R(\cdot,u)u$, where $u$ is a unit vector,
 has eigenvalues $2$ on $\R Ju$ and $1/2$ on $\{u,Ju\}^\perp$. The diameter is $R_*$.
For $0<r<R_*$ the polar volume density with respect to $dr\,d\theta$ and the volume of
 a ball are
 \begin{equation}\label{eq:volmodel}
 \mathcal J_{\FS}(r)=\frac{\sin(\sqrt2r)}{\sqrt2}
       \left(\sqrt2\sin\frac r{\sqrt2}\right)^{2m-2},
 \qquad V(r)=V_*\sin^{2m}\frac r{\sqrt2}.
\end{equation}
The principal curvatures of $\partial B_p(r)$ are
 \begin{equation}\label{eq:shape-model}
  \sqrt2\cot(\sqrt2r),\qquad
  \frac1{\sqrt2}\cot\frac r{\sqrt2}
 \end{equation}
in the Hopf direction and in the remaining directions, respectively.
\end{proposition}
\begin{proof}
For orthonormal vectors $u,Y$ on $\CP^m$,
 \[
 \sec(u,Y)=\tfrac12\bigl(1+3\ip{Ju}{Y}^2\bigr).
 \]
This gives the two eigenvalues of $R(\cdot,u)u$. Since $J$ is
parallel, the corresponding eigenspaces are parallel along a radial
geodesic. For a Jacobi field $W$ with $W(0)=0$ and $W'(0)\perp u$,
the Jacobi equation gives the respective factors
 \[
 F_H(r)=\frac{\sin(\sqrt 2r)}{\sqrt 2},\qquad
 F_T(r)=\sqrt2\sin\frac r{\sqrt2}.
 \]
The cut locus of $p$ is the orthogonal projective hyperplane
at distance $\Rstar$. For $r<\Rstar$ we have
$\mathcal J_{\FS}=F_H F_T^{2m-2}$. Taking the logarithmic
derivatives of $F_H$ and $F_T$ gives \eqref{eq:shape-model}.
Integrating the volume element and using
$|S^{2m-1}|=2\pi^m/(m-1)!$ gives \eqref{eq:volmodel}.
Since the cut locus has measure zero, $V(\Rstar)=\Vstar$.
\end{proof}

Fix $p\in\CP^m$. Let $\rho=d(p,\cdot)$ and
$v_0=(V(\rho)/V_*)^{1/m}$. We now compute the Green function
of $L$ with pole at $p$.

\begin{proposition}\label{prop:greenmodel}
On $\CP^m$ the function $G_p=v_0^{1-m}$ satisfies
\begin{equation}\label{eq:modelgreen}
 \left(m-1-\tfrac12\Delta\right)G_p=m(m-1)V_*\delta_p .
\end{equation}
For $0<\rho<R_*$, put $f_0=\log v_0$ and
$x_0=|\nabla f_0|^2/2$. Then
\begin{equation}\label{eq:modelx}
 x_0=\cot^2(\rho/\sqrt2),\qquad v_0(1+x_0)=1 .
\end{equation}
The eigenvalues of $\nabla^2f_0$ on $\R\partial_\rho$,
$\R J\partial_\rho$ and their common orthogonal complement are
respectively
\begin{equation}\label{eq:modelH}
 -(1+x_0),\qquad x_0-1,\qquad x_0 .
\end{equation}
\end{proposition}
\begin{proof}
For $p=[W]$ and $q=[U]$ the projective distance formula gives
\[
 v_0(q)=1-\frac{|\ip{U}{W}|^2}{|U|^2|W|^2}.
\]
In particular, $v_0$ is smooth across the cut locus. By
\eqref{eq:volmodel}, $f_0'=\sqrt2\cot(\rho/\sqrt2)$ and
$f_0''=-(1+x_0)$. The other eigenvalues of $\nabla^2 f_0$
are obtained by multiplying \eqref{eq:shape-model} by $f_0'$.
Taking the trace and using $v_0=e^{f_0}$, we have
\[
 \tfrac12\Delta f_0=(m-1)x_0-1,\qquad
 \Delta v_0=2m-2(m+1)v_0.
\]
For any real number $\gamma$ the chain rule now gives
\[
 \frac{\Delta e^{-\gamma f_0}}{2e^{-\gamma f_0}}
       =\gamma+\gamma(\gamma-m+1)x_0 .
\]
Since $x_0$ is nonconstant, the right hand side is constant for
$\gamma\ne0$ only when $\gamma=m-1$. Thus $LG_p=0$ away from $p$,
by continuity also at the cut locus. Near $p$ we have
$G_p=(\rho^2/2)^{1-m}(1+O(\rho^2))$, where the second factor is
smooth. The flux of $-\tfrac12\nabla G_p$ across
$\partial B_p(\rho)$ therefore tends to
\[
 (m-1)2^{m-1}|S^{2m-1}|=m(m-1)V_* .
\]
This proves \eqref{eq:modelgreen}.
\end{proof}

\begin{remark}\label{rem:helgason}
For a smooth function $\varphi$ on $\CP^m$, let $M_r\varphi(p)$
denote its average over $\partial B_p(r)$. Multiplying the
volume element in \eqref{eq:volmodel} by $v_0^{1-m}$ gives
\[
 \frac{1}{mV_*}\int_{\CP^m}G_p(q)\varphi(q)\dd V(q)
 =\int_0^{R_*} M_r\varphi(p)\,v_0'(r)\dd r .
\]
Applying $L$ in the variable $p$ gives $(m-1)\varphi(p)$.
This is the special case of Helgason's formula
\cite[Lemma~6.2]{Helgason} with exponent zero, real dimension
$2m$ and $\lambda=1/\sqrt2$. See also Warner
\cite[Section~3]{Warner} for Green functions on $\CP^m$.
\end{remark}

The following example of Fan, Xiong and Yang
\cite[Example~5.1]{FXY} shows that a lower bound on the Ricci
curvature does not suffice for a pointwise comparison of volume
densities in geodesic polar coordinates.

\begin{proposition}\label{prop:counter}
The product $M=S^2(1/\sqrt3)\times S^2(1/\sqrt3)$ is K\"ahler--Einstein with
 $\Ric=3g$. For every $p\in M$ there is a direction $\theta\in S_pM$ in which the
 geodesic polar density is strictly larger than that of $\CP^2$ at all sufficiently
 small radii.
\end{proposition}
\begin{proof}
Consider a unit speed geodesic whose projections on the two
factors have equal speed. The radial curvature operator has
eigenvalues $3/2,3/2,0$. The first two correspond to the normal
directions in the respective factors, and the last to the mixed
direction. Since the product is locally symmetric, the Jacobi equation
reduces to three scalar equations. Put
 \[
 F_K(r)=\frac{\sin(\sqrt K r)}{\sqrt K}\quad(K>0),
 \qquad F_0(r)=r .
 \]
The volume density is the product of the three corresponding
functions $F_K$. On $\CP^2$ the values of $K$ are $2,1/2,1/2$.
For small $r$ we have
 \[
 \log\frac{F_K(r)}r=-\frac{K}{6}r^2-\frac{K^2}{180}r^4
                       -\frac{K^3}{2835}r^6+O(r^8).
 \]
In both cases $\sum K=3$ and $\sum K^2=9/2$, while
 \[
  2(3/2)^3=27/4,\qquad 2^3+2(1/2)^3=33/4.
 \]
Consequently,
 \begin{equation}\label{eq:obstructionintro}
 \log\frac{\mathcal J_{\mathrm{prod}}(r,\theta)}{\mathcal J_{\FS}(r)}
 =\frac{r^6}{1890}+O(r^8).
\end{equation}
Taking the radial derivative, we obtain
$\Delta r_{\mathrm{prod}}-\Delta r_{\FS}=r^5/315+O(r^7)$.
Thus the pointwise Laplacian comparison also fails in this direction.
\end{proof}

\section{The Green function and the K\"ahler structure}\label{sec:hessian}
Let $M$ be as in Theorem~\ref{thm:relative}. By the theorem of
Bonnet and Myers, $M$ is compact and
\begin{equation}\label{eq:diam}
 \operatorname{diam}(M)\leq\pi\sqrt{\frac{2m-1}{m+1}}<2\pi .
\end{equation}
Fix $p\in M$ and let $\rho=d(p,\cdot)$. On $\CP^m$ the function
$f_0=\log v_0$ satisfies $\Delta f_0=(m-1)|\nabla f_0|^2-2$.
We seek a function $f_p$ satisfying the same equation on
$M\setminus\{p\}$, with $e^{f_p}\sim\rho^2/2$ at $p$.
Putting $G_p=e^{-(m-1)f_p}$, we are led to the equation
\begin{equation}\label{eq:green}
 LG_p=m(m-1)V_*\delta_p,\qquad L=m-1-\tfrac12\Delta.
\end{equation}
Here $\delta_p$ denotes the Dirac mass at $p$. We write
$T=\Oinf(\rho^\alpha)$ if $|\nabla^jT|=O(\rho^{\alpha-j})$
near $p$ for each $j\geq0$.

\begin{lemma}\label{lem:green}
Equation \eqref{eq:green} has a unique distributional solution $G_p$, smooth and
 positive away from $p$. Near the pole,
 \begin{equation}\label{eq:asymptoticG}
 G_p=\left(\frac{\rho^2}{2}\right)^{1-m}
                 \left(1+\Oinf(\rho^{3/2})\right).
 \end{equation}
\end{lemma}
\begin{proof}
Since $m\geq2$, $L$ is invertible. The maximum principle implies
that $L^{-1}$ preserves nonnegativity. By duality the same holds
for distributions. Choose a cut-off function $\chi$ supported in
a normal ball $B_p(\rho_0)$ and equal to one near $p$. Let
$\widetilde G_p=\chi(\rho^2/2)^{1-m}$. In normal coordinates the
coefficients of the second and first derivatives in $\Delta-\Delta_{\R^{2m}}$ are
$\Oinf(\rho^2)$ and $\Oinf(\rho)$, respectively. It follows that
$h=L\widetilde G_p$ on $M\setminus\{p\}$ satisfies
$h=\Oinf(\rho^{2-2m})$. In particular, $h$ is locally integrable.
The flux of $-\tfrac12\nabla\widetilde G_p$ across
$\partial B_p(\rho)$ tends to
 \[
  (m-1)2^{m-1}\abs{S^{2m-1}}=m(m-1)\Vstar .
 \]
We integrate by parts on $M\setminus B_p(\rho)$ and let $\rho\to0$.
The boundary term involving the normal derivative of the test
function is $O(\rho)$. Hence, in the sense of distributions,
 \[
  L\widetilde G_p=m(m-1)\Vstar\delta_p+h
 \]
on $M$. It follows that $G_p=\widetilde G_p+w$, where $w=-L^{-1}h$.

To estimate $w$, let
 \[
  \beta(\rho)=\int_\rho^{\rho_0}t^{3-2m}\dd t .
 \]
For $m=2$, $\beta(\rho)=\log(\rho_0/\rho)$, and for $m>2$,
$\beta(\rho)=(\rho^{4-2m}-\rho_0^{4-2m})/(2m-4)$.
Since $\Delta\rho=(2m-1)/\rho+O(\rho)$, we have
 \[
 L\beta=(m-1)\beta+\rho^{2-2m}(1+O(\rho^2)).
 \]
There is no mass at $p$ since $\rho^{2m-1}(|\beta'|+\beta)\to0$.
We can thus choose positive constants $K_1$ and $K_2$ such that
 \[
 L(K_1\chi\beta+K_2)\geq |h|
 \]
in the sense of distributions. Applying $L^{-1}$, we obtain
$|w|\leq K_1\chi\beta+K_2$ away from $p$.

On the rescaled annulus $1/2<|y|<2$, set $w_t(y)=w(ty)$ and $g_t=g_{ij}(ty)dy^idy^j$. We have
 \[
  \left(t^2(m-1)-\tfrac12\Delta_{g_t}\right)w_t=-t^2 h(t\cdot).
 \]
As $t\to0$, $g_t$ converges smoothly to the Euclidean metric.
Moreover, $\norm{w_t}_{C^0}\leq C\beta(t)$ and
$\norm{t^2h(t\cdot)}_{C^{k,1/2}}=O(t^{4-2m})=O(\beta(t))$.
The interior Schauder estimates \cite{GT} imply that
$\norm{w_t}_{C^{k+2,1/2}}\leq C_k\beta(t)$ on $3/4<|y|<3/2$.
Returning to the original coordinates, we have
 \[
  |\nabla^jw|\leq C_j\rho^{-j}\beta(\rho)
              =O(\rho^{7/2-2m-j})
 \]
for each $j\geq0$. This proves \eqref{eq:asymptoticG} also when $m=2$.
Since $G_p$ is positive near $p$, the strong maximum principle
implies that it is positive on $M\setminus\{p\}$.
\end{proof}

In what follows we write
\[
 f=f_p=-\frac{1}{m-1}\log G_p,\qquad
 v=v_p=e^f,\qquad x=\tfrac12|\nabla f|^2.
\]

\begin{lemma}\label{lem:scalar}
On $M\setminus\{p\}$ we have
 \begin{align}
 \tfrac12\Delta f&=(m-1)x-1,\label{eq:trace}\\
 \Delta v&=2v(mx-1)=m\frac{\abs{\nabla v}^2}{v}-2v.\label{eq:vPDE}
 \end{align}
Moreover, as $\rho\to0$,
 \begin{align}
 f&=\log(\rho^2/2)+\Oinf(\rho^{3/2}),\notag\\
 \nabla^2 f&=\Oinf(\rho^{-2}),\notag\\
 x&=2\rho^{-2}+\Oinf(\rho^{-1/2}),\label{eq:asymptoticfx}\\
 \nabla x&=-4\rho^{-3}\partial_\rho+\Oinf(\rho^{-3/2}).\notag
 \end{align}
Furthermore, $v$ extends to a $C^2$ function on $M$ with
$v(p)=0$, $\nabla v(p)=0$ and $\nabla^2v(p)=\Id$.
\end{lemma}
\begin{proof}
Since $\Delta G_p=2(m-1)G_p$ off $p$, substituting $G_p=e^{-(m-1)f}$ gives
 \[
  2(m-1)=-(m-1)\Delta f+(m-1)^2\abs{\nabla f}^2.
 \]
This proves \eqref{eq:trace}, and \eqref{eq:vPDE} follows by
differentiating $v=e^f$. The estimates in \eqref{eq:asymptoticfx}
follow from \eqref{eq:asymptoticG}. In particular,
$v=\rho^2/2+\Oinf(\rho^{7/2})$, which gives the asserted extension.
Observe that $\{x>0\}$ is dense, since \eqref{eq:trace} rules out
the possibility that $f$ is constant on an open set.
\end{proof}

Equation \eqref{eq:trace} determines only the trace of $\nabla^2 f$.
On a K\"ahler manifold we may also consider $K=JY$, where
$Y=\nabla f$. At a regular point the integral curves of $Y$ and $K$
have the same speed. One is normal to the level set of $f$, the
other lies in it. We compare their accelerations $\nabla_Y Y$
and $\nabla_K K$.

We identify a symmetric two-tensor $H$ with the corresponding
endomorphism and denote its Hermitian and anti-Hermitian parts by
\[
 H^+=\tfrac12(H-JHJ),\qquad H^-=\tfrac12(H+JHJ).
\]
These are orthogonal and satisfy $H^+J=JH^+$ and $H^-J=-JH^-$.
For $H=\nabla^2 f$, the Bochner formula involves the sum
$|H^+|^2+|H^-|^2$. The difference of the same two terms occurs
in the formula for $\divg(\nabla_K K)$.

\begin{lemma}\label{lem:accelerations}
Let $f$ be a smooth real-valued function on a K\"ahler manifold.
If $Y=\nabla f$, $K=JY$ and $H=\nabla^2 f$, then
\begin{align}
 \nabla_Y Y-\nabla_KK&=2H^+Y,\qquad
 \nabla_Y Y+\nabla_KK=2H^-Y,\label{eq:acc}\\
 \divg(\nabla_Y Y)&=|H^+|^2+|H^-|^2+\Ric(Y,Y)
                  +\ip{Y}{\nabla\Delta f},\label{eq:accY}\\
 \divg(\nabla_K K)&=-|H^+|^2+|H^-|^2+\Ric(Y,Y).
 \label{eq:Hamiltonian}
\end{align}
\end{lemma}
\begin{proof}
Since $J$ is parallel, $\nabla K=JH$. Hence $\nabla_K K=JHJY$
and $\nabla_Y Y=HY=\tfrac12\nabla|Y|^2$, proving \eqref{eq:acc}.
Equation \eqref{eq:accY} is the Bochner formula. To prove
\eqref{eq:Hamiltonian}, observe that $\divg K=\tr(JH)=0$ since
$H$ is symmetric and $J$ is skew-symmetric. Commuting derivatives
gives
\[
 \divg(\nabla_K K)
 =(\nabla_iK^j)(\nabla_jK^i)+\Ric(K,K)
 =\ip{JHJ}{H}+\Ric(K,K).
\]
Since $JHJ=H^--H^+$ and the Ricci tensor is $J$-invariant,
the last expression is $|H^-|^2-|H^+|^2+\Ric(Y,Y)$,
as asserted.
\end{proof}

In particular, on subtracting \eqref{eq:Hamiltonian} from
\eqref{eq:accY}, the terms $\Ric(Y,Y)$ and $|H^-|^2$ cancel.
It follows from \eqref{eq:acc} that
\[
 \divg(H^+Y)=|H^+|^2+\tfrac12\ip{Y}{\nabla\Delta f}.
\]

We now take $f=f_p$. On $\CP^m$, \eqref{eq:modelH} gives
\[
 \nabla_Y Y=-(1+x)Y,\qquad \nabla_KK=(1-x)Y .
\]
Thus $-\nabla x$ and $U=2Y-\nabla_KK$ agree on the model. On $M$ we have
\begin{equation}\label{eq:difference}
 U+\nabla x=2(H^++\Id)Y .
\end{equation}
Thus on $\CP^m$ we have $H^+Y=-Y$, and adding a multiple of
$(H^++\Id)Y$ to $-\nabla x$ leaves the field unchanged.
On $M$, Lemma~\ref{lem:accelerations} and \eqref{eq:trace} imply
\begin{align}
 \Delta x&=|H^+|^2+|H^-|^2+\Ric(Y,Y)+2(m-1)\ip{Y}{HY},
 \notag\\
 -\divg U&=-|H^+|^2+|H^-|^2+\Ric(Y,Y)-2\Delta f.
 \label{eq:pair}
\end{align}
In $a\Delta x-b\divg U$, the terms $\Ric(Y,Y)$ and $|H^-|^2$
both have coefficient $a+b$. The coefficient of $|H^+|^2$ is $a-b$.

\section{The comparison field and its divergence}\label{sec:divergence}

We first determine the radial vector field on $\CP^m$ whose
divergence is $-1$ away from $p$ and whose flux at $p$ is $V_*$.
By the divergence theorem, its flux across $\partial B_p(r)$ is
$V_*-V(r)$. Writing this field as $P(x)Y/2$, we obtain
\begin{equation}\label{eq:speed}
 \tfrac12P(x)\sqrt{2x}=\frac{V_*-V(r)}{V'(r)}=\frac1{s'(r)},
 \qquad x=\cot^2(r/\sqrt2).
\end{equation}
Write $T=1+x$. Since $V(r)=V_*T^{-m}$ and
$V'(r)=m\sqrt{2x}\,V(r)$, we have
\begin{equation}\label{eq:weights}
 P(x)=\frac{T^m-1}{mx}=\int_0^1(1+tx)^{m-1}\dd t,\qquad
 xTP'=\big((m-1)x-1\big)P+1 .
\end{equation}
On $M$ we seek a field of the form
\begin{equation}\label{eq:trial}
 2X=b(x)U-a(x)\nabla x,\qquad T(a+b)=P .
\end{equation}
Since $U=-\nabla x=TY$ on $\CP^m$, the condition $T(a+b)=P$
determines the sum of the coefficients. By \eqref{eq:pair}, we
may vary their difference without affecting the Ricci term.
Keeping $Y$ fixed, we choose $a-b$ so that the terms of first
order in the difference between $\nabla^2 f$ and the model Hessian
vanish in $\divg X$.

For this purpose let $A=H^+$ and, at a point where $x>0$, let
\[
 \Pi=\frac{Y\otimes Y+K\otimes K}{2x}
\]
be the orthogonal projection onto the complex line spanned by $Y$.
Here $(Y\otimes Y)W=\ip YW Y$. By \eqref{eq:modelH} the Hermitian
and anti-Hermitian parts of the model Hessian are $x\Id-T\Pi$
and $-\tfrac12(Y\otimes Y-K\otimes K)$, respectively. We put
\begin{align}
 B&=A-x\Id+T\Pi,\qquad
 C=H-A+\tfrac12(Y\otimes Y-K\otimes K),\label{eq:errors}\\
 Z&=\nabla x+TY,\qquad
 \defect=\Ric(Y,Y)-(m+1)|Y|^2 .\notag
\end{align}
Then $B$ is Hermitian and $C$ is anti-Hermitian. Moreover,
$\tr B=0$ by \eqref{eq:trace}. Observe that $C$, $Z$ and $\defect$
are smooth across the critical set of $f$.

\begin{lemma}\label{lem:erroralg}
On the regular set of $f$ we have
\begin{align}
 BY&=(A+\Id)Y,\qquad Z=(B+C)Y,\qquad U=TY+(B-C)Y,
 \label{eq:Z}\\
 (\nabla^2v)^-&=vC,\label{eq:purev}\\
 |BY|^2&\leq x|B|^2,\qquad |CY|^2\leq x|C|^2 .
 \label{eq:Bvectorineq}
\end{align}
In particular, $BY$ extends smoothly across the critical set.
\end{lemma}
\begin{proof}
The identities in \eqref{eq:Z} follow from $\Pi Y=Y$,
$HY=\nabla x$ and \eqref{eq:difference}. Taking the anti-Hermitian
part of $\nabla^2v=v(H+Y\otimes Y)$ gives \eqref{eq:purev}.
To prove \eqref{eq:Bvectorineq}, let $S$ denote either $B$ or $C$
and put $e=Y/\sqrt{2x}$. Since $SJ=\pm JS$, $|SJe|=|Se|$.
The orthogonality of $e$ and $Je$ now gives
$|S|^2\geq |Se|^2+|SJe|^2=|SY|^2/x$.
\end{proof}

We now choose $a$ and $b$ as follows. Set
\begin{equation}\label{eq:X}
 F=\frac{P-1}{m-1},\qquad a=F',\qquad b=\frac{F}{xT}.
\end{equation}
It follows from \eqref{eq:weights} that $T(a+b)=P$ and that $a$
and $b$ extend smoothly to $x=0$, with $a(0)=b(0)=1/2$.
Then $X$ in \eqref{eq:trial} is precisely the field $X_p$ in
\eqref{eq:introfield}. Write $D=D_p$.

\begin{samepage}
\begin{proposition}\label{prop:positive}
At every regular point of $f$,
\begin{align}
 2D={}&(a+b)\defect+a'|Z|^2
 +(a-b)|B|^2-b'|BY|^2\notag\\
 &\quad +(a+b)|C|^2+b'|CY|^2 .\label{eq:nonnegative}
\end{align}
In particular,
\begin{equation}\label{eq:coercive}
 2D\geq (a+b)\defect+\frac{xa}{T}|B|^2+a|C|^2,
 \qquad a\geq\tfrac12.
\end{equation}
At a critical point $2D=|C|^2$.
\end{proposition}
\end{samepage}
\begin{proof}
For the moment, let $a$ and $b$ be any smooth functions satisfying
$T(a+b)=P$. By \eqref{eq:pair},
\begin{align*}
 -2\divg X={}&a\big(|H|^2+2(m-1)\ip Y{HY}\big)
 +b\big(|H^-|^2-|H^+|^2-2\Delta f\big)\\
 &+(a+b)\Ric(Y,Y)+a'|HY|^2-b'\ip{HY}U .
\end{align*}
With $Y$ fixed, write $H=H_0+B+C$, where $H_0$ is the model
Hessian in \eqref{eq:modelH} with radial direction $Y/|Y|$.
Since $\tr B=0$ and $CJ=-JC$, we have
\[
 \ip{H_0}B=-\frac{T}{x}\ip{BY}Y,\qquad
 \ip{H_0}C=-\ip{CY}Y.
\]
For the terms involving $a'$ and $b'$, we use \eqref{eq:Z} to write
\begin{align*}
 |HY|^2&=T^2|Y|^2-2T\ip ZY+|Z|^2,\\
 \ip{HY}U&=-T^2|Y|^2+2T\ip{CY}Y+|BY|^2-|CY|^2 .
\end{align*}
Substituting $\Ric(Y,Y)=(m+1)|Y|^2+\defect$, we see that the
constant term is $2$, since $\divg X=-1$ on $\CP^m$. The terms
quadratic in $B$ and $C$ are those in \eqref{eq:nonnegative}.
Using $P'=a+b+T(a'+b')$, we find that the linear terms are
\begin{equation}\label{eq:firstvar}
 2\big((m-1)a-P'\big)\ip{CY}Y+
 2\left((m-1)a-Ta'-\frac{T}{x}(a-b)\right)\ip{BY}Y .
\end{equation}
For the coefficient of $\ip{CY}Y$ to vanish, we must take
$a=P'/(m-1)$. By \eqref{eq:weights}, $b=P/T-a=F/(xT)$.
Differentiating $xTb=F$, we obtain
\[
 \frac{T}{x}(a-b)=a+b+Tb'=P'-Ta',
\]
so that the coefficient of $\ip{BY}Y$ also vanishes. This proves
\eqref{eq:nonnegative}.

By \eqref{eq:weights}, $a'\geq0$ and $a\geq a(0)=1/2$.
Since $F$ is convex and $F(0)=0$, $a=F'\geq F/x=Tb$. Also,
\[
 b+xb'=\frac{a-xb}{T}\geq0,\qquad
 a-b-xb'=\frac{x(a+b)}T .
\]
By \eqref{eq:Bvectorineq}, the coefficients of $|B|^2$ and $|C|^2$
in a lower bound for $2D$ can be taken, for either sign of $b'$, to be
\begin{align*}
 \min\{a-b,a-b-xb'\}&\geq xa/T,\\
 \min\{a+b,a+b+xb'\}&\geq a,
\end{align*}
respectively. This proves \eqref{eq:coercive}. At a critical point
we have $Y=0$, $\Delta f=-2$ and $a=b=1/2$. The last assertion
follows from \eqref{eq:pair}.
\end{proof}

\begin{remark}
If we use only the gradient field in \eqref{eq:trial}, then
$b=0$ and $a=P/T$. By \eqref{eq:weights}, the linear terms in
\eqref{eq:firstvar} reduce to
\[
 \frac{2}{xT}\big((P-1)\ip{CY}Y-\ip{BY}Y\big).
\]
Even if $B=0$, the sign of $\ip{CY}Y$ is not determined by
\eqref{eq:trace}. To see the role of the complex structure,
write \eqref{eq:trial} in the form
\[
       2X_p=-\frac PT\nabla x+2b(H^++\Id)Y .
\]
By \eqref{eq:Z} the last term is $2bBY$. It vanishes on $\CP^m$.
With the choice of $b$ in \eqref{eq:X}, its contribution to
$-2\divg X_p$ cancels both linear terms.
\end{remark}

\section{Volume comparison and rigidity}\label{sec:comparison}
We first determine the contribution of the pole to $\divg X_p$.

\begin{proposition}\label{thm:deficit}
For every $p\in M$ there exist a vector field $X_p\in L^1(M,TM)$
and a nonnegative function $D_p\in L^1(M)$. Both are smooth on
$M\setminus\{p\}$, where they are given by \eqref{eq:introfield}.
They satisfy
\begin{equation}\label{eq:measure}
 \divg X_p=V_*\delta_p-(1+D_p)\,dV
\end{equation}
as measures. In particular,
\begin{equation}\label{eq:deficit}
 V_*-\operatorname{Vol}(M)=\int_M D_p\dd V .
\end{equation}
\end{proposition}
\begin{proof}
As $x\to\infty$, \eqref{eq:weights} and \eqref{eq:X} give
$a=x^{m-2}/m+O(x^{m-3})$ and $b=O(x^{m-3})$.
Since $U=\Oinf(\rho^{-3})$, \eqref{eq:asymptoticfx} yields
\begin{equation}\label{eq:Xasymp}
 X_p=\frac{2^{m-1}}m\rho^{1-2m}
       \big(\partial_\rho+\Oinf(\rho^{3/2})\big).
\end{equation}
In particular, $X_p$ is integrable near $p$, and its flux across
$\partial B_p(\rho)$ tends to $2^{m-1}|S^{2m-1}|/m=V_*$ as
$\rho\to0$. Since the outward unit normal of $M\setminus B_p(\rho)$
is $-\partial_\rho$, the divergence theorem gives
\[
 \int_{M\setminus B_p(\rho)}(1+D_p)\dd V
 =\int_{\partial B_p(\rho)}\ip{X_p}{\partial_\rho}\dd A\to V_*.
\]
Since $D_p\geq0$ by Proposition~\ref{prop:positive}, \eqref{eq:deficit}
follows by monotone convergence. Applying the same argument to
$\varphi X_p$ for $\varphi\in C^\infty(M)$ proves \eqref{eq:measure}.
\end{proof}

We next consider the integral curves of $X_p$ issuing from $p$.

\begin{lemma}\label{thm:flow}
Let $s(r)=-\log(1-V(r)/V_*)$. There is a unique map
$\Phi_p:(0,R_*)\times S_pM\to M\setminus\{p\}$ satisfying
\begin{equation}\label{eq:flow}
 \partial_r\Phi_p=s'(r)X_p(\Phi_p),\qquad
 \exp_p^{-1}\Phi_p(r,\theta)=r\theta+o(r)\quad\text{as }r\to0.
\end{equation}
The map $\Phi_p$ is a diffeomorphism onto an open subset of $M$.
For $0<R<R_*$ the boundary of $\Omega_p(R)$ is the smooth
embedded sphere $\Phi_p(\{R\}\times S_pM)$.
\end{lemma}
\begin{proof}
In geodesic polar coordinates $(\rho,\omega)$ about $p$,
\eqref{eq:Xasymp} implies that $X_p^\rho>0$ for $\rho$ sufficiently
small. Along an integral curve we have
\[
 \frac{d\omega}{d\rho}=\frac{X_p^\omega}{X_p^\rho}
 =O(\rho^{1/2})
\]
with the same estimate for all angular derivatives. The right hand
side extends continuously to $\rho=0$ and is uniformly Lipschitz in
$\omega$. Let $\omega(\rho,\theta)$ be the solution with initial
value $\theta$. For each sufficiently small $\rho>0$ the map
$\theta\mapsto\omega(\rho,\theta)$ is a diffeomorphism of $S_pM$,
and $\omega(\rho,\theta)=\theta+O(\rho^{3/2})$. The time required
to reach $\partial B_p(\rho)$ is
\[
 t=\int_0^\rho\frac{du}{X_p^\rho(u,\omega(u,\theta))}
   \sim \frac{\rho^{2m}}{2^m}.
\]
This is a strictly increasing function of $\rho$ and is smooth for
$\rho>0$. Since $s(r)\sim r^{2m}/2^m$, putting $t=s(r)$ gives
\eqref{eq:flow} near $p$. Conversely, the estimate on $d\omega/d\rho$
shows that every integral curve approaching $p$ has a limiting
direction there.

A trajectory starting away from $p$ cannot enter a sufficiently
small ball about $p$ in positive time, since $X_p^\rho>0$ near $p$.
Compactness of $M$ therefore gives existence for all positive time.
Continuing the flow from a small transverse sphere, we obtain a
local diffeomorphism for all $t>0$. A point in the image determines
both the time needed to reach $p$ under the backward flow and the
limiting direction at $p$. This proves injectivity. Finally, the map
extends continuously to $r=0$ by setting $\Phi_p(0,\theta)=p$.
The image of $[0,R]\times S_pM$ is compact and contains a neighborhood
of $p$. Its boundary is precisely $\Phi_p(\{R\}\times S_pM)$.
\end{proof}

\begin{proof}[Proof of the comparison identities in Theorem~\ref{thm:relative}]
Let $t=s(R)$, $\Omega_t=\Omega_p(R)$ and $w(t)=W_p(R)$.
Since $\partial\Omega_t$ moves with velocity $X_p$, the first
variation of volume and the divergence theorem on the complement
of $\Omega_t$ give
\begin{align}
 w'(t)&=\int_{\partial\Omega_t}\ip{X_p}\nu\dd A
       =\int_{M\setminus\Omega_t}(1+D_p)\dd V\notag\\
      &=V_*-w(t)-\int_{\Omega_t}D_p\dd V .\label{eq:transport}
\end{align}
Here $\nu$ is the outward unit normal to $\Omega_t$, and the last
equality follows from \eqref{eq:deficit}. In particular,
$w'(t)\geq\operatorname{Vol}(M)-w(t)$. Integrating, we obtain
\[
 \operatorname{Vol}(M)-w(t)\leq e^{-t}\operatorname{Vol}(M).
\]
Letting $t\to\infty$, we see that $\Omega_p(R_*)$ has full
measure in $M$.

On $\CP^m$, $w_0(t)=V_*(1-e^{-t})$ satisfies $w_0'=V_*-w_0$.
Since $w(0)=w_0(0)=0$, subtracting \eqref{eq:transport} from this
equation and integrating gives
\begin{align*}
 w_0(t)-w(t)
 &=\int_0^t e^{u-t}\int_{\Omega_u}D_p\dd V\dd u\\
 &=\int_{\Omega_t}\big(1-e^{s(r_p)-t}\big)D_p\dd V.
\end{align*}
In the last equality we have interchanged the order of integration,
using the fact that a point $q$ enters the domain at time
$s(r_p(q))$. This proves \eqref{eq:relgap}. Also,
\[
 -w_0^2\frac{d}{dt}\frac{w}{w_0}
 =w_0\int_{\Omega_t}D_p\dd V-V_*(w_0-w)
 =V_*e^{-t}\int_{\Omega_t}(e^{s(r_p)}-1)D_p\dd V .
\]
Dividing by $w_0^2$ and multiplying by $s'(R)$ gives
\eqref{eq:reldiff}. Since $0\leq1-e^{s(r_p)-t}\leq w_0(t)/V_*$
on $\Omega_t$ and $D_p$ is integrable, $w(t)/w_0(t)\to1$ as
$t\to0$. If the derivative of the ratio vanishes at $R$, then
\eqref{eq:reldiff} and continuity imply that $D_p=0$ on
$\Omega_p(R)\setminus\{p\}$.

We note that \eqref{eq:deficit} also follows from \eqref{eq:relgap}.
When extended by zero outside $\Omega_p(R)$, the weight in the
integral increases to one almost everywhere as $R\to R_*$.
\end{proof}

\begin{remark}
There is also a pointwise comparison along the integral curves of
$X_p$. Write $\Phi_p^*dV=\mathcal J_p(r,\theta)\,dr\,d\theta$.
With respect to $dt\,d\theta$ the density is $\mathcal J_p/s'$,
whose logarithmic derivative in $t$ is $\divg X_p=-1-D_p$.
Since $\mathcal J_{\FS}/s'=(V_*-V(r))/|S^{2m-1}|$, we have
\[
 \partial_r\log\frac{\mathcal J_p(r,\theta)}{\mathcal J_{\FS}(r)}
 =-s'(r)D_p(\Phi_p(r,\theta))\leq0.
\]
The ratio tends to one as $r\to0$. Indeed, at fixed $\rho$ the
angular equation in Lemma~\ref{thm:flow} gives
$\partial_\theta\omega=\Id+O(\rho^{3/2})$ in local coordinates.
Moreover, $\partial_r\rho=s'(r)X_p^\rho\to1$ by \eqref{eq:Xasymp}.
\end{remark}

\begin{remark}\label{rem:ordering}
In general neither $W_p(R)$ nor $\operatorname{Vol}(B_p(R))$
bounds the other. For example, let $g=tg_{\FS}$, $0<t<1$, and
choose $\sqrt t\Rstar<R<\Rstar$. Then $B_p(R)=M$, whereas
$W_p(R)<\operatorname{Vol}(M)$ since $\mathcal J_p>0$ for
$R<r<\Rstar$. On the other hand, on the product in
Proposition~\ref{prop:counter}, the greatest distance from $p$ is
$\pi\sqrt{2/3}>\Rstar$. Hence $B_p(\Rstar)$ omits an open set.
Since $W_p(R)\to\operatorname{Vol}(M)$ as $R\to\Rstar$, we have
$W_p(R)>\operatorname{Vol}(B_p(R))$ for $R$ sufficiently close to
$\Rstar$.
\end{remark}

On $\CP^m$, $X_p=P(x)\nabla f/2$ by \eqref{eq:trial}. Hence
\eqref{eq:speed} implies that $r\mapsto\Phi_p(r,\theta)$ is a
unit speed geodesic. We shall show that the same holds on a flow
ball on which $D_p$ vanishes.

\begin{proposition}\label{prop:rigidity}
If $D_p=0$ on $\Omega_p(R)\setminus\{p\}$ for some $0<R\leq\Rstar$, then
 $\Phi_p(r,\theta)=\exp_p(r\theta)$ for $0<r<R$. Moreover, $\Omega_p(R)=B_p(R)$ and
 $B_p(R)$ is biholomorphically isometric to a ball of radius $R$ in $\CP^m$.
\end{proposition}
\begin{proof}
By \eqref{eq:coercive}, $C=0$ on the punctured flow ball and
$B=0$ wherever $x>0$. Hence $BY=Z=0$ by \eqref{eq:Z} and
continuity. It follows that
 \begin{equation}\label{eq:rigidZ}
  X_p=\tfrac12 P(x)\nabla f,\qquad
  \nabla\bigl(v(1+x)\bigr)=vZ=0 .
 \end{equation}
Taking the limit at $p$ gives $v(1+x)=1$ by connectedness.
Using \eqref{eq:weights}, we obtain
 \[
  X_p(v^m)=mxP(x)v^m=1-v^m .
 \]
Integrating along the flow with $v\to0$ at $p$,
 \[
  v^m(\Phi_p(r,\theta))=1-e^{-s(r)}=\frac{V(r)}{\Vstar}.
 \]
Hence $v=\sin^2(r/\sqrt2)$, $f=2\log\sin(r/\sqrt2)$ and
 $x=\cot^2(r/\sqrt2)>0$ for $0<r<R$. The flow radius $r=r_p$ is smooth there and satisfies
 \[
  \nabla r=\frac{\nabla f}{\sqrt{2x}},\qquad |\nabla r|=1 .
 \]
By \eqref{eq:rigidZ} and \eqref{eq:speed}, $\partial_r\Phi_p=\nabla r$.
Since $|\nabla r|=1$, these curves are unit speed geodesics.
Lemma~\ref{thm:flow} now gives $\Phi_p(r,\theta)=\exp_p(r\theta)$.

Hence $\Omega_p(R)=B_p(R)$, since every minimizing geodesic from
$p$ of length less than $R$ is one of these curves. Injectivity
of $\Phi_p$ then implies $r=d(p,\cdot)$.

Since $B=C=0$, \eqref{eq:errors} gives the model Hessian \eqref{eq:modelH}. As $\nabla
 f=\sqrt{2x}\nabla r$, the eigenvalues of $\nabla^2r$ tangent to the distance spheres
 are
 \[
 \frac{x-1}{\sqrt{2x}}=\sqrt2\cot(\sqrt2r),\qquad
 \frac{x}{\sqrt{2x}}=\frac1{\sqrt2}\cot(r/\sqrt2)
 \]
in the Hopf direction and on the orthogonal complement of the
radial complex line, respectively. These subspaces are parallel
along each radial geodesic. An angular Jacobi field $W$ satisfies
$\nabla_{\partial_r}W=\nabla_W\nabla r$ and $W(0)=0$. Solving in
the two subspaces with prescribed $W'(0)$ gives the factors
$F_H$ and $F_T$ of Proposition~\ref{prop:model}. By Gauss's lemma,
a complex linear isometry of the tangent spaces at the centers
induces an isometry of the balls via the exponential maps.
It is biholomorphic since both complex structures are parallel.
\end{proof}

\begin{proof}[Completion of the proof of Theorem~\ref{thm:relative}]
If the derivative vanishes at $R$, then $D_p=0$ on
$\Omega_p(R)\setminus\{p\}$ and Proposition~\ref{prop:rigidity}
applies. If the ratio has the same value at $R_1$ and $R_2$, it
is constant on $(R_1,R_2)$ by monotonicity. Letting $R\to R_2$
from below, we obtain $D_p=0$ on $\Omega_p(R_2)\setminus\{p\}$,
even when $R_2=\Rstar$. The result follows as before.
\end{proof}

\begin{proof}[Proof of Corollary~\ref{thm:zhang}]
For $m=1$ this is Bishop's theorem. For $m\geq2$,
Theorem~\ref{thm:relative} gives
\[
 \frac{\operatorname{Vol}(M)}{V_*}
 =\lim_{R\to R_*}\frac{W_p(R)}{V(R)}
 \leq\lim_{R\to0}\frac{W_p(R)}{V(R)}=1.
\]
In case of equality the ratio is identically one for every $p$.
By Theorem~\ref{thm:relative}, $M$ has constant holomorphic
sectional curvature $2$. Hence its universal cover is $\CP^m$,
and equality of the volumes implies that the covering has degree one.
\end{proof}

\begin{samepage}
\begin{remark}
For $\Ric\geq\kappa g$ with $\kappa>0$, applying
Corollary~\ref{thm:zhang} to $\kappa g/(m+1)$ gives
\[
 \operatorname{Vol}(M)\leq
 \frac1{m!}\left(\frac{2\pi(m+1)}{\kappa}\right)^m .
\]
Equality holds precisely for $\CP^m$ with the metric $(m+1)g_{\FS}/\kappa$.
\end{remark}
\end{samepage}

\section{Spectral pinching}\label{sec:spectrum}
By Proposition~\ref{prop:greenmodel}, $v_0-m/(m+1)$ is an
eigenfunction of $-\Delta$ on $\CP^m$ with eigenvalue $2(m+1)$.
For $p=[W]$ and $q=[U]$, with $|W|=|U|=1$, we have
\[
 v_0(q)-\frac{m}{m+1}
 =-\left\langle\left(P_W-\frac{\Id}{m+1}\right)U,U\right\rangle ,
\]
where $P_W$ denotes the Hermitian projection onto the line spanned
by $W$. As $W$ varies, the matrices $P_W-\Id/(m+1)$ span the space
of trace-free Hermitian matrices, of real dimension $(m+1)^2-1$.
On $M$ we shall likewise vary the pole of the Green function.

In this section we normalize the volume element by setting
\[
 d\mu=\frac{dV}{\operatorname{Vol}(M)}.
\]
All norms and inner products in $L^2$ are taken with respect to
$d\mu$. Write $\lambda_*=2(m+1)$ and $N=m^2+2m$. The eigenfunctions are
real, and $c_m,C_m$ denote constants depending only on $m$.

\begin{lemma}\label{lem:integrated}
For $u\in W^{2,2}(M)$,
 \begin{align}
 &\int_M\bigl((\Delta u)^2-2(m+1)|\nabla u|^2\bigr)\dd\mu\notag\\
 &\qquad=2\int_M\bigl(|(\nabla^2u)^-|^2+
                (\Ric-(m+1)g)(\nabla u,\nabla u)\bigr)\dd\mu\geq0.
 \label{eq:integrated}
 \end{align}
In particular, $\lambda_1\geq2(m+1)$.
\end{lemma}
\begin{proof}
For smooth $u$, set $Y=\nabla u$ and $K=JY$. Adding
 \eqref{eq:accY} and \eqref{eq:Hamiltonian} eliminates
 $|(\nabla^2u)^+|^2$ and gives
 \[
  \divg(\nabla_Y Y+\nabla_K K)
  =2|(\nabla^2u)^-|^2+2\Ric(Y,Y)+\ip{Y}{\nabla\Delta u}.
 \]
Integrating by parts, we have
$\int_M\ip{Y}{\nabla\Delta u}\dd\mu=-\int_M(\Delta u)^2\dd\mu$.
This proves \eqref{eq:integrated} for smooth $u$ and hence, by
approximation, for $u\in W^{2,2}(M)$. Taking $u$ to be a first
eigenfunction gives $\lambda_1\geq2(m+1)$.
\end{proof}

For $p\in M$, recall that $v_p=G_p^{-1/(m-1)}$ and set
\[
  \bar v_p=\int_M v_p\dd\mu,\qquad
  w_p=\frac{v_p}{\bar v_p}-1 .
 \]
By Lemma~\ref{lem:scalar}, $v_p\in C^2(M)$ and $v_p(p)=0$. In
particular, $w_p(p)=-1$ and $\int_M w_p\dd\mu=0$.

\begin{lemma}\label{lem:spectralbounds}
Suppose $\varepsilon\leq1/2$. For every $p\in M$,
 \begin{equation}\label{eq:wbound}
  \|w_p\|_2^2\leq\frac1N,\qquad
  \|w_p\|_\infty+\|\nabla w_p\|_\infty\leq C_m.
 \end{equation}
Moreover
 \begin{equation}\label{eq:wenergy}
 0\leq\int_M\bigl((\Delta w_p)^2-2(m+1)|\nabla w_p|^2\bigr)\dd\mu
      \leq C_m\varepsilon.
 \end{equation}
\end{lemma}
\begin{proof}
Fix $p$ and write $f=f_p$, $v=v_p$, $\bar v=\bar v_p$ and $w=w_p$, with
 $x=\frac12|\nabla f|^2$. Multiplying \eqref{eq:vPDE} by $v$ and integrating by parts
 gives
 \begin{equation}\label{eq:ev}
  (m+1)\int_M|\nabla v|^2\dd\mu=2\int_Mv^2\dd\mu .
 \end{equation}
The boundary term at $p$ tends to zero since
$v\partial_\rho v=O(\rho^3)$. Substituting $v=\bar v(1+w)$
in \eqref{eq:ev} and using the Poincar\'e inequality of
Lemma~\ref{lem:integrated}, we obtain
 \[
  2(m+1)^2\|w\|_2^2\leq
    (m+1)\int_M|\nabla w|^2\dd\mu=2(1+\|w\|_2^2).
 \]
This proves the first inequality in \eqref{eq:wbound} since
$(m+1)^2-1=N$.

We claim that
 \begin{equation}\label{eq:gradv}
  vx=\frac{|\nabla v|^2}{2v}\leq1 .
 \end{equation}
By Lemma~\ref{lem:scalar}, $vx\to1$ as $\rho\to0$. If the maximum
of $vx$ exceeds one, it is attained away from $p$ at a point where
$x>0$. At this point $\nabla x=-x\nabla f$, so that $-x$ is an
eigenvalue of $\nabla^2 f$ with eigenvector $\nabla f$. Applying
the Schwarz inequality to the other $2m-1$ eigenvalues and using
\eqref{eq:trace}, we obtain
 \[
  |\nabla^2f|^2\geq x^2+\frac{((2m-1)x-2)^2}{2m-1}.
 \]
At this point, by the Bochner formula and \eqref{eq:vPDE},
 \begin{align*}
 v^{-1}\Delta(vx)
 &=|\nabla^2 f|^2+\Ric(\nabla f,\nabla f)
       +2m\ip{\nabla f}{\nabla x}+2x(mx-1)\\
 &\geq 2(m-2)x+\frac4{2m-1}>0.
 \end{align*}
In the last inequality we used $\nabla x=-x\nabla f$, the preceding
estimate and $\Ric\geq(m+1)g$. This contradicts the maximum
principle and proves \eqref{eq:gradv}. In particular,
$|\nabla\sqrt v|\leq1/\sqrt2$, so that $v(q)\leq d(p,q)^2/2$.
By \eqref{eq:diam}, both $v$ and $|\nabla v|$ are bounded by a
constant depending only on $m$. Integrating \eqref{eq:green} and
using Jensen's inequality, we have
 \[
  (\bar v)^{1-m}\leq\int_M G_p\dd\mu=\frac{m}{1-\varepsilon}\leq2m.
 \]
Hence $\bar v$ is bounded below by a positive constant depending
only on $m$. This proves \eqref{eq:wbound}.

Finally, by \eqref{eq:purev}, $(\nabla^2v)^-=vC$. Substituting
this and $\nabla v=v\nabla f$ into \eqref{eq:integrated} and
applying \eqref{eq:coercive} and \eqref{eq:deficit}, we obtain
 \begin{align*}
 &\int_M\bigl((\Delta w)^2-2(m+1)|\nabla w|^2\bigr)\dd\mu\\
 &\qquad=2\int_M\frac{v^2}{(\bar v)^2}\bigl(|C|^2+\defect\bigr)\dd\mu
       \leq C_m\int_M D_p\dd\mu
       =C_m\frac{\varepsilon}{1-\varepsilon}.
 \end{align*}
 \nopagebreak
This proves \eqref{eq:wenergy}.
\end{proof}

\begin{samepage}
\begin{lemma}\label{lem:projection}
Suppose $\varepsilon\leq1/2$. Let $F$ be spanned by at most $N-1$
orthonormal eigenfunctions with eigenvalues in $(0,2(m+1)+1]$.
Denote by $P_F$ the orthogonal projection of $L^2(M,d\mu)$ onto
$F$. Then there exists $p\in M$ such that
 \begin{equation}\label{eq:separate}
  \|w_p-P_Fw_p\|_2^2\geq c_m>0.
 \end{equation}
\end{lemma}
\end{samepage}
\begin{proof}
We use a projection argument of Petersen \cite{Petersen}. Let
$e_1,\ldots,e_k$ be an orthonormal basis of $F$ consisting of
eigenfunctions. Since $\int_M\sum_i e_i^2\dd\mu=k$, we may choose
$p\in M$ with $\sum_i e_i(p)^2\leq k$. By the Schwarz inequality
and \eqref{eq:wbound},
 \[
 |P_Fw_p(p)|\leq\|w_p\|_2
          \left(\sum_{i=1}^ke_i(p)^2\right)^{1/2}
       \leq\sqrt{(N-1)/N}<1 .
 \]
As $w_p(p)=-1$, $|w_p-P_Fw_p|(p)\geq\eta_m=1-\sqrt{(N-1)/N}>0$.

If $e$ is an $L^2$-normalized eigenfunction with eigenvalue
$0<\lambda\leq2(m+1)+1$, the Bochner formula gives
 \[
  \Delta(|\nabla e|^2+2\lambda e^2)
                 \geq 2\lambda |\nabla e|^2-4\lambda^2 e^2.
 \]
At a maximum point of $|\nabla e|^2+2\lambda e^2$ we have
$|\nabla e|^2\leq2\lambda e^2$, whence
$\|\nabla e\|_\infty\leq2\sqrt\lambda\,\|e\|_\infty$.
If $|e|$ attains its maximum at $q$, it follows that
$|e|\geq\|e\|_\infty/2$ on $B_q(r_m)$, where
$r_m=1/(4\sqrt{2(m+1)+1})$. By the Bishop--Gromov volume
comparison and \eqref{eq:diam}, for any $q\in M$ we have
 \[
  \mu(B_q(r))\geq(r/(2\pi))^{2m},\qquad 0<r\leq1 .
 \]
Since $\|e\|_2=1$, we conclude that
$\|e\|_\infty+\|\nabla e\|_\infty\leq C_m$.
Each coefficient of $P_Fw_p$ in the above basis is bounded by
$\|w_p\|_2$. Since $k<N$, \eqref{eq:wbound} now gives
$\|\nabla(w_p-P_Fw_p)\|_\infty\leq C_m$. Hence
$|w_p-P_Fw_p|\geq\eta_m/2$ on a ball about $p$ whose radius
depends only on $m$. Applying the same volume comparison to this
ball proves \eqref{eq:separate}.
\end{proof}

\begin{proof}[Proof of Theorem~\ref{thm:spectrum}]
Suppose $\varepsilon\leq\varepsilon_m\leq1/2$. By
Lemma~\ref{lem:integrated} we may assume $\lambda_N>\lambda_*$.
Let $\delta=\min\{1,\lambda_N-\lambda_*\}$ and let $F$ be the sum
of the eigenspaces for $0<\lambda<\lambda_*+\delta$.
Since $\dim F\leq N-1$, we may choose $p$ as in
Lemma~\ref{lem:projection}. Only eigenvalues $\lambda\geq\lambda_*+\delta$
occur in $w_p-P_Fw_p$, as $w_p$ has mean zero. By \eqref{eq:wenergy},
\begin{align*}
 \lambda_*\delta c_m
 &\leq\lambda_*\delta\|w_p-P_Fw_p\|_2^2\\
 &\leq\int_M\bigl((\Delta w_p)^2-\lambda_*|\nabla w_p|^2\bigr)\dd\mu
 \leq C_m\varepsilon .
 \end{align*}
Choose $\varepsilon_m$ so small that
$C_m\varepsilon_m<\lambda_*c_m$. Then $\delta<1$, and hence
$\lambda_N-\lambda_*\leq C_m\varepsilon$ after adjusting $C_m$.

\begin{samepage}
To see that the order of the estimate is best possible, consider
$g_t=t g_{\FS}$, $0<t<1$. The Ricci curvature satisfies the assumed
lower bound, $\varepsilon=1-t^m$, and the first $N$ positive
eigenvalues are all equal to $2(m+1)t^{-1}$. Thus
 \[
 \frac{\lambda_j(g_t)-2(m+1)}{1-t^m}
  =\frac{2(m+1)(t^{-1}-1)}{1-t^m}
  \to\frac{2(m+1)}m
 \]
as $t\to1$.
 \end{samepage}
\end{proof}

\begin{remark}
For $\lambda_1$ the estimate also follows from a theorem of
Bourguignon, Li and Yau \cite{BLY} and the volume gap theorem of
Y.~Liu in the appendix to \cite{Zhang} (see also \cite{LMZ}).
Indeed, for $\varepsilon$ sufficiently small, $M$ is biholomorphic
to $\CP^m$ and its K\"ahler class is $t[\omega_{\FS}]$, where
$t=(1-\varepsilon)^{1/m}$. The estimate in \cite{BLY} then gives
$\lambda_1\leq2(m+1)/t$.
\end{remark}

\section*{Acknowledgements}
The first author thanks Professor Chi Li (Rutgers University) for
a helpful discussion and for his suggestions during the Summer
School in Geometric Analysis at Nanjing University in June and July 2026.

This work was supported by the Fundamental and Interdisciplinary
Disciplines Breakthrough Plan of the Ministry of Education of China
(JYB2025XDXM112).

The authors used AI tools to explore possible proofs and to check
calculations. They take sole responsibility for verifying the
arguments and calculations and for the final text.

\end{document}